\documentclass[11pt]{amsart}
\usepackage{etoolbox}

\usepackage[margin=1.1in]{geometry}
\usepackage{amsmath,amssymb,amsthm}
\usepackage{mathrsfs}
\usepackage{mathtools}
\usepackage{enumitem}
\usepackage{booktabs}
\usepackage{tikz}
\usetikzlibrary{arrows.meta,calc,decorations.pathreplacing}
\usepackage[colorlinks=true,linkcolor=blue!60!black,citecolor=green!40!black,urlcolor=blue!60!black]{hyperref}
\usepackage[capitalise,nameinlink]{cleveref}

\newtheorem{mainthm}{Theorem}

\newtheorem{theorem}{Theorem}[section]
\newtheorem{lemma}[theorem]{Lemma}
\newtheorem{proposition}[theorem]{Proposition}
\newtheorem{corollary}[theorem]{Corollary}

\theoremstyle{definition}
\newtheorem{definition}[theorem]{Definition}
\newtheorem{example}[theorem]{Example}
\newtheorem{nonexample}[theorem]{Non-example}

\theoremstyle{remark}
\newtheorem{remark}[theorem]{Remark}

\crefname{mainthm}{Theorem}{Theorems}
\crefname{nonexample}{Non-example}{Non-examples}
\crefname{problem}{Open Problem}{Open Problems}
\crefname{figure}{Figure}{Figures}
\crefname{table}{Table}{Tables}

\numberwithin{equation}{section}

\newcommand{\Z}{\mathbb{Z}}
\newcommand{\N}{\mathbb{Z}_{\ge0}}
\newcommand{\fp}{\operatorname{fp}}
\newcommand{\Ht}{\mathcal{H}}
\newcommand{\prof}[2]{\mathbf{f}_{#1}(#2)}
\newcommand{\Dur}{\mathrm{d}}
\newcommand{\Arm}{\mathcal{A}}
\newcommand{\Leg}{\mathcal{L}}

\newcommand{\Cset}{\mathscr{C}}
\newcommand{\ind}[1]{\chi\!\left(#1\right)}

\title[Folded partitions]{Folded partitions: origami folds of Young diagrams}

\author{Robert Schneider}
\address{Department of Mathematical Sciences, \newline Michigan Technological University,\newline Houghton, MI 49931, USA}
\email{robertsc@mtu.edu}

\author{Faria Tasnim}
\address{Department of Mathematical Sciences, \newline Michigan Technological University, \newline  Houghton, MI 49931, USA}
\email{fariat@mtu.edu}

\begin{document}

\begin{abstract}
In plane geometry, classical theorems can be proved using origami folds. Integer partitions also have a geometric representation, as Young diagrams; here we fold them similarly to origami. The cells to the right of the Durfee square are folded accordion-style from right to left, and the cells below it from bottom to top, until the whole diagram rests on its Durfee square. Counting the layers that each family of folds brings over each cell gives a new combinatorial object, the \emph{folded partition} diagram. We define and fully characterize folded partitions and use them to reprove Euler's $q$-series generating function $\sum_{d\geq 0}q^{d^2}(q;q)_d^{-2}$ for the partition function $p(n)$. We then determine which partitions fold into plane partitions in this way, and obtain a bijection between a class of folded partitions and certain pairs of plane partitions.
\end{abstract}

\maketitle

\section{Introduction}\label{sec:intro}

\subsection{Origami and partitions}

Paper folding enjoys a close relationship with plane geometry. Folding the three corners of a paper triangle so that they meet at the foot of an altitude lays the three angles side by side along a straight line, a proof of the angle-sum theorem that can be held in one's hand. Origami can divide a side into thirds~\cite{Haga}, trisect angles and solve cubic equations~\cite{Alperin,Hull}, and the mathematics of folding has grown into a field of its own~\cite{DemaineORourke,Hull}, with enumerative questions of its own, such as counting the ways to fold a strip of stamps~\cite{Koehler,Lunnon}.

Integer partitions also have a geometric representation: the Young diagram (or Ferrers graph). Many of the most elegant results in the theory of partitions are proved by manipulating these diagrams, from conjugation and Franklin's involution for Euler's pentagonal number theorem~\cite{Franklin} to Sylvester's constructive theory of partitions, with its arguments based on the Durfee square~\cite{Sylvester}, and Andrews' Durfee symbols~\cite{AndrewsDurfee}; see~\cite{Andrews,AndrewsEriksson,Pak} for surveys. In the same spirit in which a cube can be unfolded into a flat net without losing any information, it is natural to ask what happens when a Young diagram is treated as a sheet of paper and \emph{folded}.

Here we fold Young diagrams, and we call the result a \emph{folded partition}. 
The cells lying to the right of the Durfee square are folded back over the square from right to left in accordion fashion, and the cells lying below it are folded up from bottom to top, until the whole diagram rests on the Durfee square. We record, over each cell of the Durfee square, how many layers arrived by horizontal folds and how many by vertical folds. The result is a square array of ordered pairs that encodes the partition completely. We then connect folded partitions with plane partitions. 

\subsection{Main results}
We state our main results as Theorems A and B. Each is proved in the body of the paper, in a more precise form, as the numbered statements named in parentheses after it.

Let $\lambda$ be a partition with Durfee square of size $d$, and write $\alpha_i=\lambda_i-d$ and $\beta_j=\lambda'_j-d$ ($1\le i,j\le d$) for the lengths of its arms and legs. The folded partition $\fp(\lambda)=(x_{ij},y_{ij})_{i,j=1}^{d}$, a $d\times d$ array of pairs, records in $y_{ij}$ the number of horizontally folded layers and in $x_{ij}$ the number of vertically folded layers lying over the cell $(i,j)$ of the Durfee square (\cref{def:fp}). Our first theorem summarizes the basic structure of these objects.

\begin{mainthm}[\cref{prop:formula,thm:twovalues,thm:parity,thm:characterization,thm:reconstruction}]
\label{thm:A}
Let $\lambda$ have Durfee size $d\ge 1$.
\begin{enumerate}[label=\textup{(\roman*)}]
\item If $\alpha_i=dq_i+r_i$ with $0\le r_i<d$, then $y_{ij}=q_i+1$ for exactly $r_i$ positions $j$ of row $i$, namely the last $r_i$ positions if $q_i$ is even and the first $r_i$ positions if $q_i$ is odd, and $y_{ij}=q_i$ otherwise. The analogous statement holds for the columns $(x_{ij})_i$ with $\beta_j=dp_j+s_j$.
\item In every row of $(y_{ij})$ and every column of $(x_{ij})$ the entries take at most two values, which are consecutive integers, and every even entry precedes every odd entry.
\item The map $\lambda\mapsto\fp(\lambda)$ is injective, and its image is exactly the set of arrays satisfying the conditions of \textup{(ii)} together with a monotonicity condition; see \cref{thm:characterization,thm:reconstruction}.
\end{enumerate}
\end{mainthm}

Thus each fold profile is the most even splitting of an arm or a leg into $d$ parts, with the larger parts placed at the end or at the start according to the parity of the number of complete passes, and a folded partition carries the same information as Andrews' Durfee symbol of $\lambda$ (\cref{rem:durfeesymbol}); \cref{cor:genfun} is the Durfee square identity read through folding. The new phenomena appear when the layers are stacked.

Next we stack the layers: the \emph{height array} $\Ht(\lambda)=(1+x_{ij}+y_{ij})_{i,j}$ counts the total number of layers of paper over each cell, and $|\Ht(\lambda)|=|\lambda|$. Recall that a \emph{plane partition} is an array of nonnegative integers, with finitely many nonzero entries, that is weakly decreasing along every row and every column (\cref{def:plane}). We define an integer $a\ge0$ to be \emph{$d$-descending} if
\[
a\bmod 2d\in\{0\}\cup\{d,d+1,\dots,2d-1\};
\]
geometrically, this means that a folded strip of length $a$ ends precisely at a crease or that its last layer is laid from left to right (\cref{lem:descending}). Our second theorem determines which partitions fold into plane partitions, and what is obtained when the two families of folds are kept apart.

\begin{mainthm}[\cref{thm:plane-criterion,cor:special,thm:pairs}]
\label{thm:B}
\leavevmode
\begin{enumerate}[label=\textup{(\roman*)}]
\item The height array $\Ht(\lambda)$ is a plane partition if and only if, for every arm $\alpha_i$ that is not $d$-descending, the vertical layers strictly decrease across the unique position where the horizontal layers increase, and symmetrically for every leg $\beta_j$ that is not $d$-descending. In particular, if all arms and legs are $d$-descending, then $\Ht(\lambda)$ is a plane partition; and if $\lambda$ has no leg, then $\Ht(\lambda)$ is a plane partition if and only if all arms are $d$-descending.
\item For every $d\ge1$, the map $\lambda\mapsto\bigl((y_{ij}),(x_{ij})\bigr)$ is a bijection between partitions of Durfee size $d$ whose arm and leg lengths are all $d$-descending, and pairs $(P,Q)$ of plane partitions with at most $d$ rows and $d$ columns such that every row of $P$ and every column of $Q$, read as a sequence of length $d$ with its zeros, has the form described in \cref{thm:A}\textup{(ii)}; under it, $\Ht(\lambda)=J+P+Q$, where $J$ is the all-ones array.
\end{enumerate}
\end{mainthm}

The height map $\lambda\mapsto\Ht(\lambda)$ is not injective in general, since it forgets the directions of the folds; part (ii) shows that keeping the two families of folds apart gives a bijection. Since a row or column as in part (ii) is determined by its sum (\cref{lem:admissible}), $P$ is determined by its row sums and $Q$ by its column sums, which are the arm lengths and the leg lengths of $\lambda$: two partitions into at most $d$ parts, all of them $d$-descending. So part (ii) is the plane-partition picture of a Durfee dissection in which the arms and legs are restricted to the $d$-descending integers.


\subsection{Partitions and Young diagrams}\label{subsec:partitions}

Throughout, $\N=\{0,1,2,3, \dots\}$ denotes the nonnegative integers, $[d]=\{1,2, 3, \dots,d\}$, and for a statement $S$ we write $\ind{S}=1$ if $S$ is true and $\ind{S}=0$ otherwise.

\begin{definition}
A \emph{partition} is a multiset $\lambda=(\lambda_1,\lambda_2,\dots,\lambda_r)$ of positive integers $\lambda_1\geq\lambda_2\geq \dots \geq \lambda_r\geq 1$, which are called its \emph{parts}. Its \emph{size} is $|\lambda|=\sum_i\lambda_i$ and its \emph{length} is $\ell(\lambda)=r$. If $|\lambda|=n$ we write $\lambda\vdash n$, and $p(n)$ denotes the number of partitions of $n$. It is convenient for some of our proofs to set $\lambda_i=0$ for $i>\ell(\lambda)$.
\end{definition}

\begin{definition}
The \emph{Young} (or \emph{Ferrers}) \emph{diagram} of $\lambda$ is the set of cells
\[
[\lambda]=\{(i,j)\in\Z_{>0}^2:\ 1\le j\le\lambda_i\}.
\]
Cell $(i,j)$ is the unit square in row $i$ (counted from the top) and column $j$ (counted from the left), so the rows are left-justified and have lengths $\lambda_1,\lambda_2,\dots$ from top to bottom. The \emph{conjugate} partition $\lambda'$ is defined by $\lambda'_j=\#\{i:\lambda_i\ge j\}$; its diagram is the transpose of $[\lambda]$.
\end{definition}

\begin{definition}
The \emph{Durfee square} of $\lambda$ is the largest square $[d]\times[d]$ contained in $[\lambda]$. Its side length
\[
\Dur(\lambda)=\max\{i:\lambda_i\ge i\}\qquad(\Dur(\varnothing)=0)
\]
is the \emph{Durfee size} of $\lambda$.
\end{definition}

The Durfee square splits a diagram into three pieces. The following decomposition is classical~\cite{Andrews,Sylvester}; we record it in the form we need.

\begin{lemma}
\label{lem:durfee}
Let $\lambda$ be a partition with $d=\Dur(\lambda)\ge1$, and set
\[
D=[d]\times[d],\qquad \Arm(\lambda)=\{(i,j)\in [\lambda]: j>d\},\qquad \Leg(\lambda)=\{(i,j)\in [\lambda]: i>d\}.
\]
Then $[\lambda]=D\sqcup\Arm(\lambda)\sqcup\Leg(\lambda)$; every cell of $\Arm(\lambda)$ lies in a row $i\le d$ and every cell of $\Leg(\lambda)$ lies in a column $j\le d$. The \emph{arm lengths} $\alpha_i=\lambda_i-d$ and \emph{leg lengths} $\beta_j=\lambda'_j-d$ \textup{(}$i,j\in[d]$\textup{)} satisfy
\[
\alpha_1\ge\alpha_2\ge\dots\ge\alpha_d\ge0,\qquad \beta_1\ge\beta_2\ge\dots\ge\beta_d\ge0,\qquad |\lambda|=d^2+\sum_{i}\alpha_i+\sum_j\beta_j .
\]
Conversely, every triple $(d,\alpha,\beta)$ with $d\ge1$ and $\alpha,\beta$ weakly decreasing sequences in $\N^d$ arises from exactly one partition $\lambda$.
\end{lemma}

\begin{proof}
By maximality of $d$ we have $\lambda_{d+1}\le d$. Hence if $i>d$ then $\lambda_i\le d$, so no cell $(i,j)$ with $i>d$ has $j>d$; this shows that the three sets are disjoint and cover $[\lambda]$, and that arm cells lie in rows $i\le d$ and leg cells in columns $j\le d$. For $i\le d$ we have $\lambda_i\ge\lambda_d\ge d$, so $\alpha_i\ge0$, and $\alpha$ is weakly decreasing because $\lambda$ is. Similarly every column $j\le d$ contains the $d$ cells $(1,j),\dots,(d,j)$, so $\beta_j=\lambda'_j-d\ge0$, and $\beta$ is weakly decreasing. Counting cells gives the size formula. Conversely, given $(d,\alpha,\beta)$, the partition with $\lambda_i=d+\alpha_i$ for $i\le d$ and $\lambda_{d+i}=\#\{j\in[d]:\beta_j\ge i\}$ for $i\ge1$ is the unique partition with these data, and it has $\lambda_d\ge d$ and $\lambda_{d+1}\le d$, so its Durfee size is $d$.
\end{proof}

\begin{remark}\label{rem:durfeesymbol}
The names agree with the usual hook terminology: $\alpha_i$ is the arm length of the cell $(i,d)$ and $\beta_j$ is the leg length of the cell $(d,j)$. Up to conjugating each of its rows, the data $(d;\alpha,\beta)$ make up Andrews' Durfee symbol of $\lambda$~\cite{AndrewsDurfee}. In particular, Dyson's rank~\cite{Dyson} is $\lambda_1-\ell(\lambda)=\alpha_1-\beta_1$.
\end{remark}

Summing over $d$ and using that $1/(q;q)_d$, where $(q;q)_d=\prod_{k=1}^d(1-q^k)$, is the generating function of weakly decreasing sequences in $\N^d$ (that is, of partitions with at most $d$ parts), \cref{lem:durfee} yields the classical Durfee square identity~\cite[Chapter~2]{Andrews}
\begin{equation}\label{eq:durfee}
\sum_{n\ge0}p(n)\,q^n=\sum_{d\ge0}\frac{q^{d^2}}{(q;q)_d^{\,2}}.
\end{equation}
We shall see in \cref{cor:genfun} that \eqref{eq:durfee}, an identity due to Euler, is also the generating function of folded partitions.

\section{Folded partitions}\label{sec:folded}

\subsection{The geometric definition}

We first describe what happens to a single strip of cells when it is folded back and forth over a base of width $d$. Place the base on the interval $[0,d]$ of the real line and let the strip continue to the right. Folding along the vertical lines at $d,2d,3d,\dots$, alternately as valley and mountain folds (an accordion fold), maps a point $s\ge0$ of the strip to
\[
T_d(s)=\operatorname{dist}(s,\,2d\Z)=\min_{k\in\Z}|s-2dk|,
\]
the distance from $s$ to the nearest integer multiple of $2d$. This is the ``triangle wave'' of period $2d$ and amplitude $d$, which equals $s$ on $[0,d]$ and $2d-s$ on $[d,2d]$. The unit cell occupying $[t-1,t]$ is therefore carried onto the cell $[\varphi_d(t)-1,\varphi_d(t)]$ of the base, where $\varphi_d$ is described by the following definition.

\begin{definition}
\label{def:foldmap}
Fix $d\ge1$. For an integer $t\ge d+1$ write $t-d-1=du+v$ with $u\ge0$ and $0\le v\le d-1$, and set
\[
\varphi_d(t)=\begin{cases} d-v, & u\ \text{even},\\ 1+v, & u\ \text{odd}.\end{cases}
\]
\end{definition}

Indeed, if $u$ is even then $[t-1,t]=[d+du+v,\,d+du+v+1]$ lies in a descending branch of $T_d$ and is mapped onto $[d-v-1,d-v]$; if $u$ is odd it lies in an ascending branch and is mapped onto $[v,v+1]$. The integer $u$ indexes the successive \emph{layers} (or \emph{pieces}) of the folded strip: the cells $d+1,\dots,2d$ form layer $0$, the cells $2d+1,\dots,3d$ form layer $1$, and so on.

\begin{lemma}\label{lem:blocks}
For every $u\ge0$, the map $\varphi_d$ restricts to a bijection from the block $B_u=\{d+du+1,\dots,d+du+d\}$ onto $[d]$. It is decreasing on $B_u$ if $u$ is even and increasing on $B_u$ if $u$ is odd.
\end{lemma}

\begin{proof}
As $t$ runs through $B_u$, the remainder $v$ runs through $0,1,2, \dots,d-1$ while $u$ is fixed.
\end{proof}

Now let $\lambda$ be a partition with Durfee size $d\ge1$. By \cref{lem:durfee}, the cells of $\lambda$ to the right of the Durfee square form a region attached to the Durfee square along its right edge, and the cells below the Durfee square form a region attached along its bottom edge. We fold the first region along the vertical lines $x=d,2d,3d,\dots$ (from right to left) and the second region along the horizontal lines at depths $d,2d,3d,\dots$ (from bottom to top).

\begin{definition}
\label{def:fp}
Let $\lambda$ be a partition with $d=\Dur(\lambda)\ge1$.
\begin{enumerate}[label=(\alph*)]
\item \emph{Horizontal folding} (right to left) moves each arm cell $(i,j)\in\Arm(\lambda)$ to the cell $(i,\varphi_d(j))$ of the Durfee square.
\item \emph{Vertical folding} (bottom to top) moves each leg cell $(i,j)\in\Leg(\lambda)$ to the cell $(\varphi_d(i),j)$ of the Durfee square.
\end{enumerate}
For $i,j\in[d]$ let
\[
y_{ij}=\#\{(i,t)\in\Arm(\lambda):\varphi_d(t)=j\},\qquad x_{ij}=\#\{(t,j)\in\Leg(\lambda):\varphi_d(t)=i\}
\]
be the numbers of horizontally and vertically folded layers lying over the cell $(i,j)$. The \emph{folded partition} of $\lambda$, or its \emph{folded partition diagram}, is the $d\times d$ array of pairs
\[
\fp(\lambda)=\big((x_{ij},\,y_{ij})\big)_{i,j\in[d]}.
\]
For notational ease we drop the outer parentheses and write $\fp(\lambda)=(x_{ij},y_{ij})_{i,j\in[d]}$, or simply $(x_{ij},y_{ij})$ when the range of the indices is clear; here $x_{ij}$ and $y_{ij}$ stand for the indexed entries, so $(x_{ij},y_{ij})$ denotes the whole array of pairs. We also write $X(\lambda)=(x_{ij})$ and $Y(\lambda)=(y_{ij})$ for its two coordinate arrays. Thus the first coordinate counts vertical folds (bottom to top) and the second coordinate counts horizontal folds (right to left). As a mnemonic, $x_{ij}$ counts layers folded over creases parallel to the $x$-axis, and $y_{ij}$ layers folded over creases parallel to the $y$-axis. Every cell of the Durfee square initially carries the value $(0,0)$, and $\fp(\varnothing)$ is the empty array.
\end{definition}

\begin{remark}
\label{rem:order}
The two regions consist of strips with parallel creases, so each family of folds is a simple accordion fold that can be carried out with an actual sheet of paper cut in the shape of $[\lambda]$. The arm region and the leg region are attached to different edges of the Durfee square and meet only at its corner point, so the horizontal folds do not interact with the vertical ones. Performing the horizontal folds first (as in \cref{def:fp}) or the vertical folds first changes only which layers lie on top, not the numbers $x_{ij}$ and $y_{ij}$. Recording layer \emph{counts} rather than the physical stacking order is what makes $\fp(\lambda)$ well defined.
\end{remark}

\begin{figure}[ht]
\centering
\begin{tikzpicture}[scale=0.72]
  \fill[gray!25] (0,0) rectangle (3,-3);
  \foreach \i/\l in {1/7,2/7,3/4,4/2,5/1}{
    \foreach \j in {1,...,\l}{
      \draw (\j-1,-\i+1) rectangle (\j,-\i);
    }
  }
  \foreach \i/\j/\t in {1/4/3,1/5/2,1/6/1,1/7/1,2/4/3,2/5/2,2/6/1,2/7/1,3/4/3}{
    \node at (\j-0.5,-\i+0.5) {\footnotesize $\t$};
  }
  \foreach \i/\j/\t in {4/1/3,4/2/3,5/1/2}{
    \node at (\j-0.5,-\i+0.5) {\footnotesize $\t$};
  }
  \node at (1.5,-1.5) {\small $D$};
  \draw[very thick,dashed,black] (3,0.45) -- (3,-3.45);
  \draw[very thick,dashed,black] (6,0.45) -- (6,-2.45);
  \draw[very thick,dashed,black] (-0.45,-3) -- (3.45,-3);
  \node[above,black] at (3,0.45) {\footnotesize crease $1$};
  \node[above,black] at (6,0.45) {\footnotesize crease $2$};
  \node[left,black] at (-0.45,-3) {\footnotesize crease $1$};
  \draw[-{Stealth[length=2.2mm]},thick,black] (9.1,-1) -- (7.3,-1);
  \draw[-{Stealth[length=2.2mm]},thick,black] (2.4,-5.2) -- (2.4,-3.6);
  \node[right,align=left] at (9.2,-1) {\footnotesize horizontal folds\\[-2pt]\footnotesize (right to left)};
  \node[right,align=left] at (2.6,-4.6) {\footnotesize vertical folds\\[-2pt]\footnotesize (bottom to top)};
\end{tikzpicture}
\caption{The Young diagram of $\lambda=(7,7,4,2,1)$ with its Durfee square $D$ (gray), its arm region to the right of $D$ and its leg region below $D$. Dashed lines are the creases. Each arm cell is labeled by the column of $D$ onto which it is folded, and each leg cell by the row of $D$ onto which it is folded.}
\label{fig:diagram}
\end{figure}
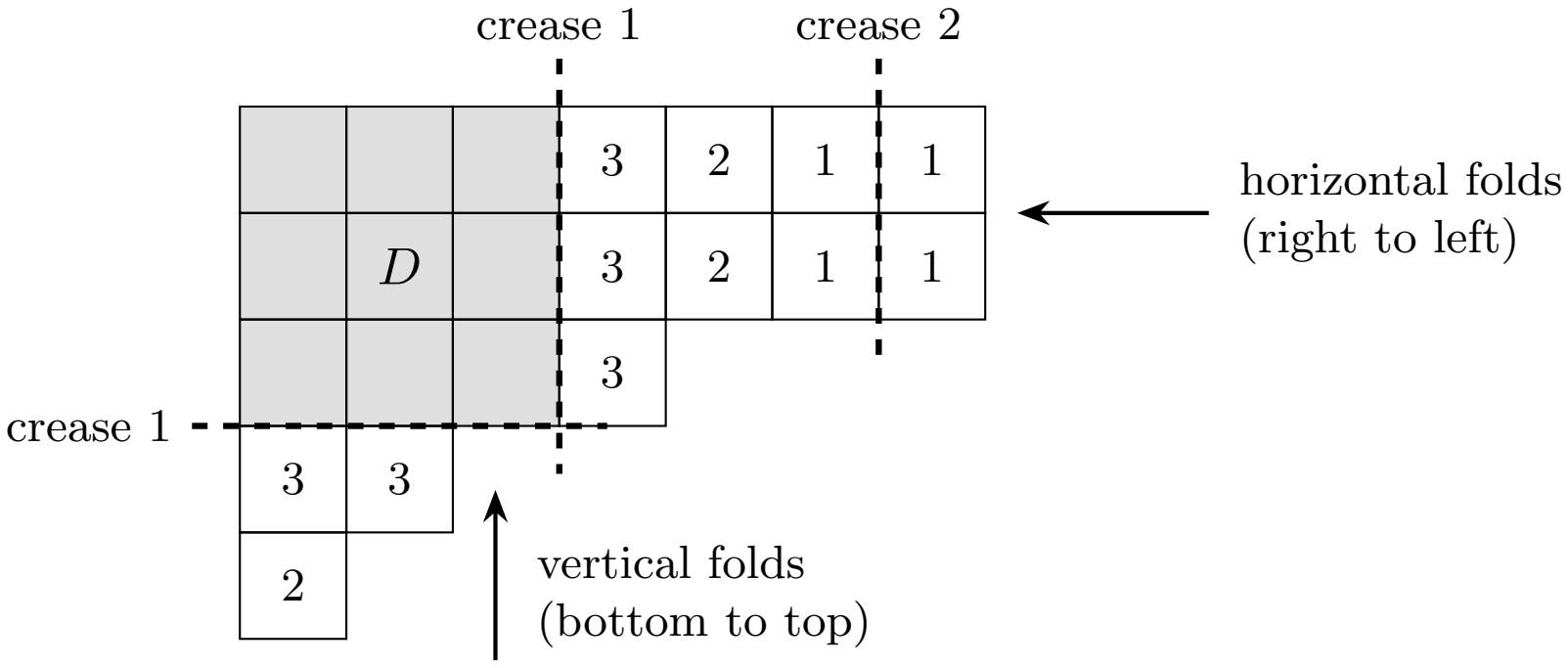

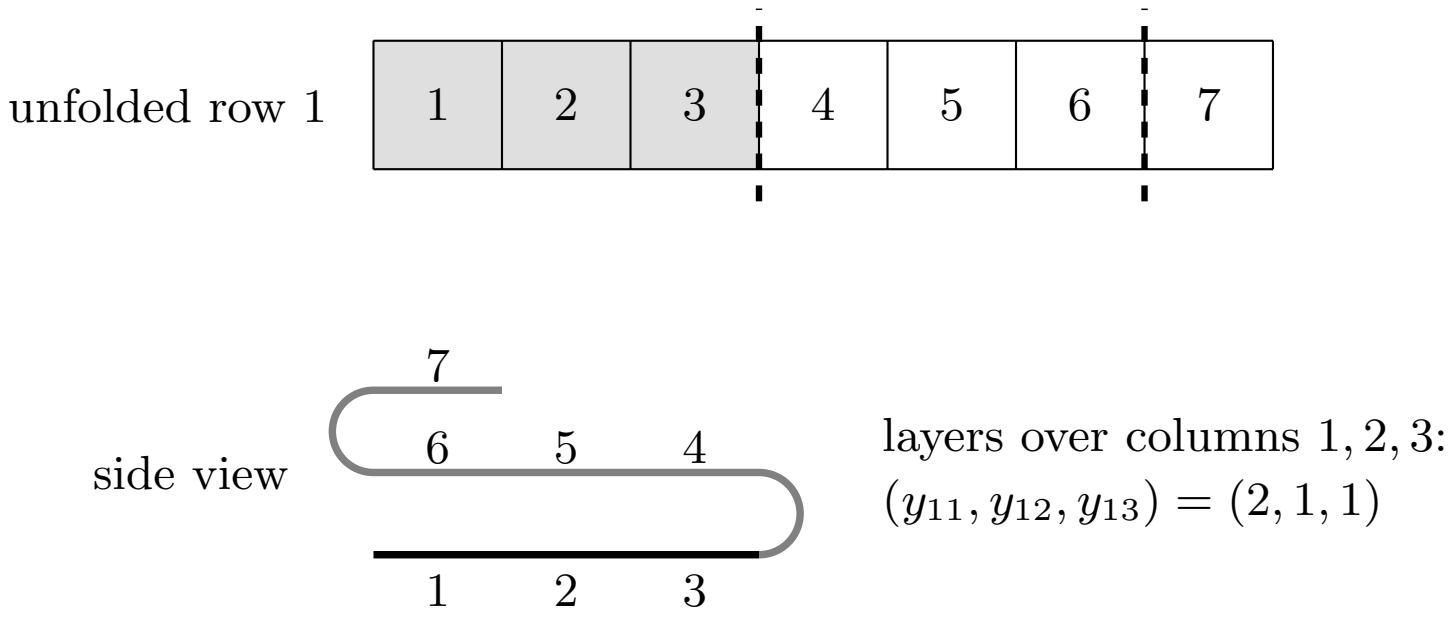
\begin{figure}[ht]
\centering
\begin{tikzpicture}[scale=0.85]
  \fill[gray!25] (0,3) rectangle (3,4);
  \draw (0,3) grid (7,4);
  \foreach \j in {1,...,7}{ \node at (\j-0.5,3.5) {\footnotesize $\j$}; }
  \draw[very thick,dashed,black] (3,2.75) -- (3,4.25);
  \draw[very thick,dashed,black] (6,2.75) -- (6,4.25);
  \node[left] at (-0.2,3.5) {\footnotesize unfolded row $1$};
  \draw[line width=1.4pt] (0,0) -- (3,0);
  \draw[line width=1.4pt,black!50] (3,0) arc[start angle=-90,end angle=90,radius=0.32] -- (0,0.64) arc[start angle=270,end angle=90,radius=0.32] -- (1,1.28);
  \foreach \x/\c in {0.5/1,1.5/2,2.5/3}{ \node[below] at (\x,0) {\footnotesize $\c$}; }
  \foreach \x/\c in {2.5/4,1.5/5,0.5/6}{ \node[above,black,inner sep=1.5pt] at (\x,0.64) {\footnotesize $\c$}; }
  \node[above,black,inner sep=1.5pt] at (0.5,1.28) {\footnotesize $7$};
  \node[left] at (-0.5,0.64) {\footnotesize side view};
  \node[right,align=left] at (3.8,0.64) {\footnotesize layers over columns $1,2,3$:\\[-1pt] \footnotesize $(y_{11},y_{12},y_{13})=(2,1,1)$};
\end{tikzpicture}
\caption{The accordion fold of the first row of $\lambda=(7,7,4,2,1)$. The base (cells $1$--$3$) is the first row of the Durfee square. Layer $0$ (cells $4,5,6$) is laid from right to left and layer $1$ (cell $7$) from left to right.}
\label{fig:sideview}
\end{figure}

\begin{example}\label{ex:main}
Let $\lambda=(7,7,4,2,1)\vdash21$. Since $\lambda_3=4\ge3$ and $\lambda_4=2<4$, the Durfee size is $d=3$. The arm lengths are $\alpha=(4,4,1)$ and, since $\lambda'=(5,4,3,3,2,2,2)$, the leg lengths are $\beta=(2,1,0)$. \Cref{fig:diagram} shows the diagram with its creases, and \cref{fig:sideview} shows the accordion fold of the first row. In row $1$ the arm cells in columns $4,5,6,7$ land on columns $3,2,1,1$ of the Durfee square, so $(y_{11},y_{12},y_{13})=(2,1,1)$. In column $1$ the leg cells in rows $4,5$ land on rows $3,2$, so $(x_{11},x_{21},x_{31})=(0,1,1)$. Altogether,
\[
\fp(\lambda)=\begin{pmatrix}(0,2)&(0,1)&(0,1)\\(1,2)&(0,1)&(0,1)\\(1,0)&(1,0)&(0,1)\end{pmatrix},
\]
as displayed in \cref{fig:fp}. The total number of recorded layers is $\sum x_{ij}+\sum y_{ij}=3+9=12=21-3^2$.
\end{example}

\begin{figure}[ht]
\centering
\begin{tikzpicture}[scale=1.15]
  \draw (0,0) grid (3,3);
  \foreach \i/\j/\e in {1/1/{(0,2)},1/2/{(0,1)},1/3/{(0,1)},
                        2/1/{(1,2)},2/2/{(0,1)},2/3/{(0,1)},
                        3/1/{(1,0)},3/2/{(1,0)},3/3/{(0,1)}}{
    \node at (\j-0.5,3.5-\i) {\small $\e$};
  }
  \node at (1.5,-0.45) {\small $\fp(\lambda)$};
  \begin{scope}[xshift=4.6cm]
    \draw (0,0) grid (3,3);
    \foreach \i/\j/\e in {1/1/3,1/2/2,1/3/2,2/1/4,2/2/2,2/3/2,3/1/2,3/2/2,3/3/2}{
      \node at (\j-0.5,3.5-\i) {\small $\e$};
    }
    \node at (1.5,-0.45) {\small $\Ht(\lambda)$};
  \end{scope}
\end{tikzpicture}
\caption{The folded partition $\fp(\lambda)$ of $\lambda=(7,7,4,2,1)$ (pairs $(x_{ij},y_{ij})$) and its height array $\Ht(\lambda)=(1+x_{ij}+y_{ij})$ from \cref{sec:plane}. The entries of $\Ht(\lambda)$ sum to $21$.}
\label{fig:fp}
\end{figure}

\subsection{The formula: Euclidean division}

For $d\ge1$ and $a\in\N$, define the \emph{fold profile} $\prof{d}{a}=(\prof{d}{a}_1,\dots,\prof{d}{a}_d)\in\N^d$ by
\begin{equation}\label{eq:profile-count}
\prof{d}{a}_j=\#\{t:\ d<t\le d+a,\ \varphi_d(t)=j\}.
\end{equation}
This is the number of layers lying over position $j$ of the base when a strip of $a$ cells attached to the right of a base of width $d$ is accordion-folded. By \cref{def:fp},
\begin{equation}\label{eq:rows-columns}
(y_{i1},\dots,y_{id})=\prof{d}{\alpha_i}\qquad\text{and}\qquad (x_{1j},\dots,x_{dj})=\prof{d}{\beta_j}\qquad(i,j\in[d]),
\end{equation}
since row $i$ contains the arm cells $(i,d+1),\dots,(i,d+\alpha_i)$ and column $j$ contains the leg cells $(d+1,j),\dots,(d+\beta_j,j)$. In other words, the rows of $Y(\lambda)$ are the fold profiles of the arms and the columns of $X(\lambda)$, read from top to bottom, are the fold profiles of the legs. The fold profile is computed by Euclidean division.

\begin{proposition}
\label{prop:formula}
Let $d\ge1$ and $a\in\N$, and write $a=dq+r$ with $q\ge0$ and $0\le r<d$. Then for $j\in[d]$,
\[
\prof{d}{a}_j=\begin{cases} q+\ind{j>d-r}, & q\ \text{even},\\[2pt] q+\ind{j\le r}, & q\ \text{odd}.\end{cases}
\]
That is,
\begin{align*}
\prof{d}{a}&=\big(\underbrace{q,\dots,q}_{d-r},\underbrace{q+1,\dots,q+1}_{r}\big) && \text{if $q$ is even},\\
\prof{d}{a}&=\big(\underbrace{q+1,\dots,q+1}_{r},\underbrace{q,\dots,q}_{d-r}\big) && \text{if $q$ is odd}.
\end{align*}
\end{proposition}

\begin{proof}
The integers $d+1,\dots,d+a$ consist of the $q$ complete blocks $B_0,\dots,B_{q-1}$ of \cref{lem:blocks}, followed by the first $r$ elements $t=d+dq+1+v$ ($0\le v\le r-1$) of the block $B_q$. By \cref{lem:blocks}, each complete block contributes exactly one layer to every position $j\in[d]$, giving $q$ layers everywhere. The remaining $r$ cells are sent by $\varphi_d$ to $d-v$ when $q$ is even, which ranges over $\{d-r+1,\dots,d\}$, and to $1+v$ when $q$ is odd, which ranges over $\{1,2, 3, \dots,r\}$.
\end{proof}

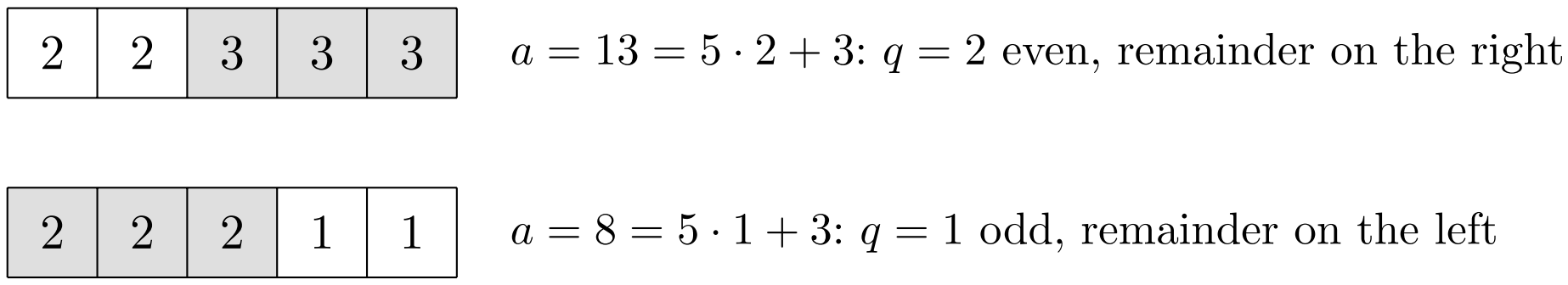
\begin{figure}[ht]
\centering
\begin{tikzpicture}[scale=0.7]
  \fill[gray!25] (2,0) rectangle (5,1);
  \draw (0,0) grid (5,1);
  \foreach \v [count=\j] in {2,2,3,3,3}{ \node at (\j-0.5,0.5) {$\v$}; }
  \node[right] at (5.4,0.5) {\small $a=13=5\cdot 2+3$:\ $q=2$ even, remainder on the right};
  \fill[gray!25] (0,-2) rectangle (3,-1);
  \draw (0,-2) grid (5,-1);
  \foreach \v [count=\j] in {2,2,2,1,1}{ \node at (\j-0.5,-1.5) {$\v$}; }
  \node[right] at (5.4,-1.5) {\small $a=8=5\cdot 1+3$:\ $q=1$ odd, remainder on the left};
\end{tikzpicture}
\caption{The fold profiles $\prof{5}{13}$ and $\prof{5}{8}$. Shaded positions carry the value $q+1$.}
\label{fig:euclid}
\end{figure}

In words: $q$ is the number of complete passes of the strip over the base and $r$ is the remainder. When $q$ is even, the remainder is laid from right to left and covers the last $r$ positions; when $q$ is odd, it is laid from left to right and covers the first $r$ positions. \Cref{fig:euclid} illustrates the two cases. Combining \eqref{eq:rows-columns} with \cref{prop:formula}, and writing
\[
\alpha_i=dq_i+r_i,\qquad \beta_j=dp_j+s_j\qquad(0\le r_i,s_j<d),
\]
we obtain the explicit formula for $\fp(\lambda)$ stated in \cref{thm:A}(i). For instance, in \cref{ex:main} we have $\alpha_1=4=3\cdot1+1$ with $q_1$ odd, giving $\prof{3}{4}=(2,1,1)$, while $\alpha_3=1=3\cdot0+1$ with $q_3$ even, giving $\prof{3}{1}=(0,0,1)$.

\subsection{Basic properties of folded partitions}

\begin{proposition}
\label{prop:size}
For every partition $\lambda$ with Durfee size $d$, we have that
\begin{equation}\label{eq:size}
|\lambda|=d^2+\sum_{i,j=1}^{d}x_{ij}+\sum_{i,j=1}^{d}y_{ij}.
\end{equation}
\end{proposition}

\begin{proof}
By \eqref{eq:profile-count}, $\sum_j\prof{d}{a}_j=a$. Hence by \eqref{eq:rows-columns} the entries of $Y(\lambda)$ sum to $\sum_i\alpha_i$ and those of $X(\lambda)$ sum to $\sum_j\beta_j$, and the claim follows from \cref{lem:durfee}.
\end{proof}

The next two results make precise that each row of horizontal fold counts and each column of vertical fold counts contains at most two numbers, which are consecutive, and that these numbers occur in a rigid parity pattern.

\begin{proposition}
\label{thm:twovalues}
Let $\lambda$ have Durfee size $d$. For each $i\in[d]$, the entries of row $i$ of $Y(\lambda)$ lie in $\{q_i,q_i+1\}$, and for each $j\in[d]$, the entries of column $j$ of $X(\lambda)$ lie in $\{p_j,p_j+1\}$. In particular, the largest and smallest entries in each such row or column differ by at most $1$.
\end{proposition}

\begin{proof}
Immediate from \eqref{eq:rows-columns} and \cref{prop:formula}.
\end{proof}

\begin{remark}
\Cref{thm:twovalues} concerns rows of $Y(\lambda)$ and columns of $X(\lambda)$, which are the directions in which the folds act. Columns of $Y(\lambda)$ need not take consecutive values: in \cref{ex:main} the first column of $Y(\lambda)$ is $(2,2,0)$.
\end{remark}

\begin{proposition}
\label{thm:parity}
Read each row of $Y(\lambda)$ from left to right and each column of $X(\lambda)$ from top to bottom. Then every even entry precedes every odd entry. Consequently each such line is uniformly even, uniformly odd, or of even--odd type, and a line of odd--even type never occurs.
\end{proposition}

\begin{proof}
By \eqref{eq:rows-columns} it suffices to examine $\prof{d}{a}$ with $a=dq+r$. If $r=0$ the profile is constant. If $r>0$ and $q$ is even, the profile reads $q$ (even) and then $q+1$ (odd). If $r>0$ and $q$ is odd, it reads $q+1$ (even) and then $q$ (odd). In all cases the even entries come first.
\end{proof}

\Cref{thm:twovalues,thm:parity} together characterize fold profiles.

\begin{definition}
A sequence $v=(v_1,\dots,v_d)\in\N^d$ is \emph{admissible} if $\max_k v_k-\min_k v_k\le1$ and there are no indices $k<l$ with $v_k$ odd and $v_l$ even.
\end{definition}

\begin{lemma}\label{lem:admissible}
For each $d\ge1$, the map $a\mapsto\prof{d}{a}$ is a bijection from $\N$ onto the set of admissible sequences in $\N^d$, with inverse $v\mapsto v_1+\dots+v_d$.
\end{lemma}

\begin{proof}
Fold profiles are admissible by the proofs of \cref{thm:twovalues,thm:parity}, and $\prof{d}{a}$ has entry sum $a$, so the map is injective. Conversely, let $v$ be admissible. If $v$ is constant, say equal to $c$, then $v=\prof{d}{dc}$. Otherwise $v$ takes exactly the two values $m$ and $m+1$, and $v$ has $r$ entries equal to $m+1$ with $1\le r\le d-1$. If $m$ is even, the parity condition forces all entries $m$ to precede all entries $m+1$, so $v=(m^{d-r},(m+1)^{r})=\prof{d}{dm+r}$. If $m$ is odd, the entries $m+1$ are even and must come first, so $v=((m+1)^r,m^{d-r})=\prof{d}{dm+r}$. In each case \cref{prop:formula} gives the stated equality.
\end{proof}

\begin{lemma}
\label{lem:monotone}
For $a\in\N$ we have $\prof{d}{a+1}=\prof{d}{a}+\mathbf{e}_{\varphi_d(d+a+1)}$, where $\mathbf{e}_k$ is the $k$-th standard basis vector. Consequently, $a\le b$ implies $\prof{d}{a}_j\le\prof{d}{b}_j$ for all $j\in[d]$.
\end{lemma}

\begin{proof}
The first statement is immediate from \eqref{eq:profile-count}: lengthening the strip by one cell adds one layer at the position where the new cell lands. Monotonicity follows by induction.
\end{proof}

We can now describe exactly which arrays of pairs are folded partitions. The conditions below can be read as the rules of a ``legal'' folded partition.

\begin{theorem}
\label{thm:characterization}
Let $d\ge1$ and let $X=(x_{ij})$ and $Y=(y_{ij})$ be $d\times d$ arrays with entries in $\N$. Then $(x_{ij},y_{ij})=\fp(\lambda)$ for some partition $\lambda$ with $\Dur(\lambda)=d$ if and only if
\begin{enumerate}[label=\textup{(F\arabic*)}]
\item\label{F1} every row of $Y$ \textup{(}read left to right\textup{)} and every column of $X$ \textup{(}read top to bottom\textup{)} is admissible, and
\item\label{F2} every column of $Y$ is weakly decreasing from top to bottom, and every row of $X$ is weakly decreasing from left to right.
\end{enumerate}
In that case $\lambda$ is unique.
\end{theorem}

\begin{proof}
Suppose $\big((x_{ij},y_{ij})\big)=\fp(\lambda)$. Condition \ref{F1} holds by \eqref{eq:rows-columns} and \cref{lem:admissible}. Since $\alpha_1\ge\dots\ge\alpha_d$, \cref{lem:monotone} gives $\prof{d}{\alpha_i}_j\ge\prof{d}{\alpha_{i+1}}_j$, so the columns of $Y$ are weakly decreasing; similarly $\beta_1\ge\dots\ge\beta_d$ shows that the rows of $X$ are weakly decreasing. This is \ref{F2}.

Conversely, assume \ref{F1} and \ref{F2}. By \cref{lem:admissible}, row $i$ of $Y$ equals $\prof{d}{\alpha_i}$ with $\alpha_i=\sum_j y_{ij}$, and column $j$ of $X$ equals $\prof{d}{\beta_j}$ with $\beta_j=\sum_i x_{ij}$. By \ref{F2}, $\alpha_1\ge\dots\ge\alpha_d$ and $\beta_1\ge\dots\ge\beta_d$. By \cref{lem:durfee} there is a unique partition $\lambda$ with Durfee size $d$, arm lengths $\alpha$ and leg lengths $\beta$, and $\fp(\lambda)=(x_{ij},y_{ij})$ by \eqref{eq:rows-columns}. Uniqueness follows from \cref{thm:reconstruction} below.
\end{proof}

\begin{proposition}
\label{thm:reconstruction}
The map $\lambda\mapsto\fp(\lambda)$ is injective. More precisely, $\lambda$ is recovered from the size $d$ of the array together with the fold counts by
\[
\lambda_i=d+\sum_{j=1}^d y_{ij}\quad(i\le d),\qquad
\lambda'_j=d+\sum_{i=1}^d x_{ij}\quad(j\le d),
\]
and $\lambda_{d+k}=\#\{j\in[d]:\sum_i x_{ij}\ge k\}$ for $k\ge1$.
\end{proposition}

\begin{proof}
The size of the array is $d=\Dur(\lambda)$, and by \eqref{eq:rows-columns} the row sums of $Y(\lambda)$ are the arm lengths and the column sums of $X(\lambda)$ are the leg lengths. These data determine $\lambda$ by \cref{lem:durfee}, which also gives the formula for $\lambda_{d+k}$.
\end{proof}

\Cref{prop:formula,thm:twovalues,thm:parity,thm:characterization,thm:reconstruction} together prove \cref{thm:A}.

\begin{remark}\label{rem:directions}
The \emph{numbers} appearing in a folded partition do not determine $\lambda$ by themselves; it is essential to know which numbers come from horizontal folds and which from vertical folds. For example, $(3,1)$ and $(2,1,1)$ both have Durfee size $1$, and
\[
\fp\big((3,1)\big)=\big((1,2)\big),\qquad \fp\big((2,1,1)\big)=\big((2,1)\big).
\]
The same two numbers $1,2$ occur, and the partitions are distinguished only by the directions of the folds. Thus the entries of a folded partition are not unique as numbers, but a folded partition defined together with its folding directions is unique. In \cref{sec:plane} we study what survives when the directions are forgotten entirely.
\end{remark}

Conjugation of $\lambda$ interchanges the roles of the two folding directions.

\begin{proposition}
\label{prop:conjugation}
For every partition $\lambda$, the folded partition of the conjugate is obtained by transposing and interchanging coordinates:
\[
\fp(\lambda')_{ij}=(y_{ji},\,x_{ji})\qquad(i,j\in[d]).
\]
Equivalently, $X(\lambda')=Y(\lambda)^{\mathsf T}$ and $Y(\lambda')=X(\lambda)^{\mathsf T}$.
\end{proposition}

\begin{proof}
Transposing the diagram $[\lambda]$ preserves the Durfee square and exchanges arm and leg regions, so $\Dur(\lambda')=d$, the arm lengths of $\lambda'$ are $\beta$ and its leg lengths are $\alpha$. By \eqref{eq:rows-columns}, $Y(\lambda')_{ij}=\prof{d}{\beta_i}_j=X(\lambda)_{ji}$ and $X(\lambda')_{ij}=\prof{d}{\alpha_j}_i=Y(\lambda)_{ji}$.
\end{proof}

Consequently, unfolding the conjugate folded partition recovers the conjugate partition $\lambda'$.

\begin{nonexample}\label{ex:counter}
Consider the array
\[
\begin{pmatrix}(2,0)&(1,0)&(1,0)\\(2,1)&(1,0)&(1,0)\\(0,1)&(0,1)&(0,1)\end{pmatrix}.
\]
It is not a folded partition, and \cref{thm:characterization} shows exactly why. The first column of $X$ is $(2,2,0)$, whose values are not consecutive, contradicting \cref{thm:twovalues}: a leg with $\sum_i x_{i1}=4$ cells would have profile $\prof{3}{4}=(2,1,1)$. The second row of $Y$ is $(1,0,0)$, which is of odd--even type, contradicting \cref{thm:parity}: an arm of length $1$ has profile $\prof{3}{1}=(0,0,1)$. Finally, the first column of $Y$ is $(0,1,1)$, which is not weakly decreasing, violating \ref{F2}. Attempting to unfold this array therefore produces a broken diagram that is not the Young diagram of any partition.
\end{nonexample}

Finally, \cref{thm:characterization,thm:reconstruction} show that folded partitions with Durfee size $d$ correspond to pairs of weakly decreasing sequences in $\N^d$. Counting them by \eqref{eq:size} gives the following.

\begin{corollary}
\label{cor:genfun}
Let $\mathcal{F}_d$ denote the set of $d\times d$ arrays of pairs satisfying \ref{F1} and \ref{F2}, where $\mathcal{F}_0$ consists of the empty array alone, and define the weight of an array by \eqref{eq:size}, so that the empty array has weight $0$. Then we have that
\[
\sum_{d\ge0}\ \sum_{F\in\mathcal{F}_d}q^{\,d^2+\sum x_{ij}+\sum y_{ij}}=\sum_{d\ge0}\frac{q^{d^2}}{(q;q)_d^{\,2}}=\sum_{n\ge0}p(n)\,q^n .
\]
\end{corollary}

\begin{proof}
By \cref{lem:admissible} and \ref{F2}, an element of $\mathcal{F}_d$ is the same as a pair of weakly decreasing sequences $\alpha,\beta\in\N^d$, with weight $d^2+|\alpha|+|\beta|$. The first equality follows. The second is \eqref{eq:durfee}; it also follows directly from the left-hand double sum, which by \cref{thm:characterization,thm:reconstruction} generates every folded partition diagram, and thus every partition $\lambda$, exactly once, with weight $q^{|\lambda|}$ by \eqref{eq:size}. 
\end{proof}

\section{Plane partitions and folded partitions}\label{sec:plane}

\subsection{Plane partitions and the height array}

\begin{definition}\label{def:plane}
A \emph{plane partition} of $n$ is an array $\pi=(\pi_{ij})_{i,j\ge1}$ of nonnegative integers with finitely many nonzero entries such that $\sum_{i,j}\pi_{ij}=n$ and the entries are weakly decreasing along every row and every column:
\[
\pi_{ij}\ge\pi_{i,j+1}\qquad\text{and}\qquad\pi_{ij}\ge\pi_{i+1,j}.
\]
\end{definition}

Plane partitions were introduced by MacMahon~\cite{MacMahon}, who proved that their generating function is $\prod_{k\ge1}(1-q^k)^{-k}$; see also~\cite{Andrews,Bressoud,Stanley}. A partition is a plane partition with a single row, so plane partitions are a two-dimensional generalization of partitions. After folding, a Young diagram becomes a stack of paper over a square, which is naturally a two-dimensional array of numbers.

\begin{definition}\label{def:height}
Let $\lambda$ be a partition with $d=\Dur(\lambda)\ge1$. The \emph{height array} of $\lambda$ is the $d\times d$ array
\[
\Ht(\lambda)=(h_{ij})_{i,j\in[d]},\qquad h_{ij}=1+x_{ij}+y_{ij},
\]
which counts the total number of layers of paper (including the cell of the Durfee square itself) lying over the cell $(i,j)$ after folding.
\end{definition}

By \cref{prop:size}, $\Ht(\lambda)$ is a $d\times d$ array of positive integers with $|\Ht(\lambda)|=|\lambda|$. It is natural to ask which partitions fold into plane partitions, that is, for which $\lambda$ the array $\Ht(\lambda)$ is a plane partition, and whether $\lambda$ is then determined by $\Ht(\lambda)$. The height array of \cref{ex:main} is not a plane partition, since its first column $(3,4,2)$ is not weakly decreasing (see \cref{fig:fp}).

\subsection{Which partitions fold into plane partitions}

By \cref{thm:characterization}, the columns of $Y(\lambda)$ and the rows of $X(\lambda)$ are always weakly decreasing. The only obstruction to $\Ht(\lambda)$ being a plane partition therefore comes from the rows of $Y(\lambda)$ and the columns of $X(\lambda)$, that is, from the fold profiles. Here the parity of the number of complete passes matters: if the remainder of a strip is laid from left to right, the profile decreases, while if it is laid from right to left, it increases.

\begin{definition}
Let $d\ge1$. A nonnegative integer $a$ is \emph{$d$-descending} if its fold profile $\prof{d}{a}$ is weakly decreasing.
\end{definition}

\begin{lemma}\label{lem:descending}
Let $a=dq+r$ with $0\le r<d$. The following are equivalent:
\begin{enumerate}[label=\textup{(\alph*)}]
\item $a$ is $d$-descending;
\item $r=0$ or $q$ is odd;
\item $a\bmod 2d\in\{0\}\cup\{d,d+1,\dots,2d-1\}$.
\end{enumerate}
If $a$ is not $d$-descending, then $q$ is even, $1\le r\le d-1$, and $\prof{d}{a}=(q^{d-r},(q+1)^r)$ has exactly one ascent, located between positions $c=d-r$ and $c+1$, where it increases by $1$.
\end{lemma}

\begin{proof}
By \cref{prop:formula}, $\prof{d}{a}$ is constant if $r=0$, equals $((q+1)^r,q^{d-r})$ if $q$ is odd, and equals $(q^{d-r},(q+1)^r)$ if $q$ is even. The first two are weakly decreasing, and the third is not when $r\ge1$. This proves (a)$\Leftrightarrow$(b) and the final statement. For (b)$\Leftrightarrow$(c), write $q=2k+\varepsilon$ with $\varepsilon\in\{0,1\}$; then $a\bmod 2d=\varepsilon d+r$. If $\varepsilon=1$ this lies in $\{d,d+1, \dots,2d-1\}$, and if $\varepsilon=0$ it equals $r$, which lies in the allowed set exactly when $r=0$.
\end{proof}

Geometrically, $a$ is $d$-descending exactly when the last layer of the folded strip is laid from left to right, or the strip ends precisely at a crease. In terms of the number of creases $\lceil a/d\rceil$ used by a strip with $r>0$, the strip is $d$-descending exactly when this number is even. For $d=2$, the $2$-descending integers are those with $a\not\equiv1\pmod 4$.

We can now answer the first question completely. The following theorem and \cref{cor:special} are the precise form of \cref{thm:B}(i).

\begin{theorem}
\label{thm:plane-criterion}
Let $\lambda$ have Durfee size $d\ge1$, with arm lengths $\alpha_i=dq_i+r_i$ and leg lengths $\beta_j=dp_j+s_j$. Then $\Ht(\lambda)$ is a plane partition if and only if both of the following hold:
\begin{enumerate}[label=\textup{(P\arabic*)}]
\item\label{P1} for every $i\in[d]$ such that $\alpha_i$ is not $d$-descending, $x_{i,c}>x_{i,c+1}$ where $c=d-r_i$;
\item\label{P2} for every $j\in[d]$ such that $\beta_j$ is not $d$-descending, $y_{\rho,j}>y_{\rho+1,j}$ where $\rho=d-s_j$.
\end{enumerate}
\end{theorem}

\begin{proof}
Consider two horizontally adjacent cells of row $i$:
\[
h_{i,j}-h_{i,j+1}=(x_{i,j}-x_{i,j+1})+(y_{i,j}-y_{i,j+1}).
\]
The first difference is nonnegative by \ref{F2}. By \cref{lem:descending}, the second difference is nonnegative for all $j$ when $\alpha_i$ is $d$-descending; otherwise it equals $-1$ for $j=c=d-r_i$ and is $0$ for all other $j$. Hence row $i$ of $\Ht(\lambda)$ is weakly decreasing if and only if either $\alpha_i$ is $d$-descending or $x_{i,c}-x_{i,c+1}\ge1$. The same argument applied to vertically adjacent cells, with the roles of $X$ and $Y$ exchanged, shows that column $j$ of $\Ht(\lambda)$ is weakly decreasing if and only if either $\beta_j$ is $d$-descending or $y_{\rho,j}-y_{\rho+1,j}\ge1$.
\end{proof}

In words: an increase in the horizontal layers of a row must be compensated by a strict decrease in the vertical layers at the same place, and vice versa. By \eqref{eq:rows-columns} and \cref{prop:formula} the conditions \ref{P1} and \ref{P2} are explicit in terms of $\alpha$ and $\beta$; for instance, \ref{P1} says that $\prof{d}{\beta_c}_i>\prof{d}{\beta_{c+1}}_i$.

Two special cases are worth recording. When $\lambda$ has no leg there is nothing to compensate, and \cref{thm:plane-criterion} becomes particularly simple.

\begin{corollary}\label{cor:special}
Let $\lambda$ have Durfee size $d\ge1$.
\begin{enumerate}[label=\textup{(\roman*)}]
\item If all arm lengths and all leg lengths of $\lambda$ are $d$-descending, then $\Ht(\lambda)$ is a plane partition.
\item Suppose $\ell(\lambda)=d$, so that $\lambda$ has no cells below its Durfee square. Then $\Ht(\lambda)$ is a plane partition if and only if every arm length $\alpha_i$ is $d$-descending. Dually, if $\lambda_1=d$, then $\Ht(\lambda)$ is a plane partition if and only if every leg length $\beta_j$ is $d$-descending.
\end{enumerate}
\end{corollary}

\begin{proof}
In case \textup{(i)}, \ref{P1} and \ref{P2} are vacuous. In case \textup{(ii)}, if $\ell(\lambda)=d$ then $\beta=0$ and $X(\lambda)=0$, so \ref{P2} is vacuous and \ref{P1} fails for every $\alpha_i$ that is not $d$-descending. The dual statement follows by \cref{prop:conjugation}, since $\Ht(\lambda')=\Ht(\lambda)^{\mathsf T}$.
\end{proof}

The converse of \cref{cor:special}\textup{(i)} is false, because the two families of folds can compensate each other.

\begin{example}\label{ex:compensation}
Let $\lambda=(3,2,1,1,1)\vdash8$. Then $d=2$, $\alpha=(1,0)$ and, since $\lambda'=(5,2,1)$, $\beta=(3,0)$. The arm $\alpha_1=1$ is not $2$-descending. We find $Y(\lambda)=\begin{pmatrix}0&1\\0&0\end{pmatrix}$, $X(\lambda)=\begin{pmatrix}2&0\\1&0\end{pmatrix}$, and
\[
\Ht(\lambda)=\begin{pmatrix}3&2\\2&1\end{pmatrix},
\]
which is a plane partition of $8$. Here \ref{P1} holds because $c=d-r_1=1$ and $x_{11}=2>0=x_{12}$.
\end{example}

\begin{table}[tbp]
\centering
\small
\setlength{\aboverulesep}{0pt}\setlength{\belowrulesep}{0pt}
\begin{tabular}{rrrr@{\hspace{1.3em}}|@{\hspace{1.3em}}rrrr}
\toprule
\rule{0pt}{2.6ex}\rule[-1.1ex]{0pt}{0pt}$n$ & $p(n)$ & $P(n)$ & $C(n)$ & $n$ & $p(n)$ & $P(n)$ & $C(n)$\\
\midrule
\rule{0pt}{2.6ex}1 & 1 & 1 & 1 & 13 & 101 & 57 & 33\\
2 & 2 & 2 & 2 & 14 & 135 & 85 & 47\\
3 & 3 & 3 & 3 & 15 & 176 & 102 & 50\\
4 & 5 & 5 & 5 & 16 & 231 & 141 & 66\\
5 & 7 & 5 & 5 & 17 & 297 & 164 & 70\\
6 & 11 & 8 & 8 & 18 & 385 & 234 & 100\\
7 & 15 & 11 & 9 & 19 & 490 & 266 & 100\\
8 & 22 & 19 & 13 & 20 & 627 & 350 & 131\\
9 & 30 & 22 & 14 & 21 & 792 & 401 & 147\\
10 & 42 & 31 & 21 & 22 & 1002 & 496 & 184\\
11 & 56 & 33 & 21 & 23 & 1255 & 569 & 194\\
\rule[-1.1ex]{0pt}{0pt}12 & 77 & 50 & 32 & 24 & 1575 & 738 & 257\\
\bottomrule
\end{tabular}
\vspace{8pt}
\caption{Enumerative data. $P(n)$ is the number of $\lambda\vdash n$ for which $\Ht(\lambda)$ is a plane partition, and $C(n)$ is the number of $\lambda\vdash n$ whose arm and leg lengths are all $\Dur(\lambda)$-descending.}
\label{tab:data}
\end{table}

\Cref{tab:data} records the number $P(n)$ of partitions of $n$ that fold into plane partitions, next to the number $C(n)$ of partitions of $n$ whose arm and leg lengths are all $d$-descending, where $d$ is the Durfee size of the partition.\footnote{Of course, closed formulas for $P(n)$ and $C(n)$ would be desirable to prove.} By \cref{cor:special}\textup{(i)} we have that $C(n)\le P(n)$, and the difference counts the partitions in which the two families of folds compensate each other, as in \cref{ex:compensation}. The data were computed by direct enumeration; the same computation confirms \cref{thm:characterization,thm:plane-criterion} for all partitions of $n\le 34$.

\begin{remark}\label{rem:noninjective}
We turn to the second question. In general the answer is negative: the height array forgets the directions of the folds (\cref{rem:directions}). For instance, each of the $n$ hooks $(n-k,1^k)$, $0\le k\le n-1$, has Durfee size $1$ and height array $(n)$, since for $d=1$ every partition is a hook and $\Ht(\lambda)=(1+\beta_1+\alpha_1)=(|\lambda|)$.
\end{remark}

Keeping the two fold directions apart, however, yields the bijection of \cref{thm:B}(ii). Let $\Cset_d$ be the set of partitions of Durfee size $d$ whose arm lengths and leg lengths are all $d$-descending.

\begin{theorem}\label{thm:pairs}
The map $\lambda\mapsto(Y(\lambda),X(\lambda))$ is a bijection from $\Cset_d$ onto the set of pairs $(P,Q)$ of $d\times d$ arrays with entries in $\N$, weakly decreasing along rows and columns \textup{(}i.e.\ plane partitions with at most $d$ rows and $d$ columns\textup{)}, such that every row of $P$ and every column of $Q$, read as a sequence of length $d$ with its zeros, is admissible. Under this bijection $|\lambda|=d^2+|P|+|Q|$ and $\Ht(\lambda)=J+P+Q$, where $J$ is the all-ones $d\times d$ array.
\end{theorem}

\begin{proof}
For $\lambda\in\Cset_d$, the rows of $Y(\lambda)$ are weakly decreasing by \cref{lem:descending} and its columns by \ref{F2}; similarly for $X(\lambda)$. Conversely, a pair $(P,Q)$ as in the statement satisfies \ref{F1} and \ref{F2}, so it equals $(Y(\lambda),X(\lambda))$ for a unique $\lambda$ by \cref{thm:characterization}, and the arm and leg lengths of $\lambda$ are $d$-descending because the corresponding profiles are weakly decreasing.
\end{proof}
\section{Closing thoughts}\label{sec:outlook}
In this paper we use origami-like methods to express the Young diagram of a partition as a $d\times d$ array of ordered pairs that  completely encodes the part sizes and other properties of the partition, where $d$ is the side length of its Durfee square. We use folded partitions to reprove a partition generating function result of Euler, and draw connections to plane partitions. It is our hope that by working with folded partition diagrams, further classical results can be proved by alternative methods and new results can be discovered.

\section*{Methods}

The second author devised folded partitions as a PhD student in combinatorics and partition theory at Michigan Technological University; the definitions, theorems and proofs were developed and written up by the authors. The text of the completed first draft was checked, revised and condensed with the assistance of three distinct AI agents from Claude (Anthropic), who also generated the figure code, suggested \cref{rem:durfeesymbol} and recomputed \cref{tab:data}; the authors checked the examples and small cases by hand, and one of these agents independently rechecked every result against all partitions of $n\le34$. The authors checked and edited each AI update, and take full responsibility for the paper and its content.


\section*{Acknowledgments}
The authors are grateful to Brian Hopkins for suggesting the connection to plane partitions.


\end{document}